\documentclass[11pt,reqno]{amsart}
\usepackage[T1]{fontenc}
\usepackage[utf8]{inputenc}
\usepackage{lmodern}
\usepackage[letterpaper,margin=.94in,top=.78in,bottom=.78in]{geometry}
\usepackage{amssymb,mathtools}
\usepackage{tikz}
\usetikzlibrary{arrows.meta,positioning}
\usepackage[colorlinks=true,linkcolor=black,citecolor=black,urlcolor=black,pdfencoding=auto]{hyperref}
\usepackage[expansion=false]{microtype}
\theoremstyle{plain}
\newtheorem{theorem}{Theorem}[section]
\newtheorem{lemma}[theorem]{Lemma}
\newtheorem{proposition}[theorem]{Proposition}
\newtheorem{corollary}[theorem]{Corollary}
\theoremstyle{definition}
\newtheorem{example}[theorem]{Example}
\theoremstyle{remark}
\newtheorem{remark}[theorem]{Remark}
\numberwithin{equation}{section}
\hypersetup{pdftitle={Counterexamples to the Massey Vanishing Conjecture for odd primes},
 pdfauthor={Ján Mináč, Nguyễn Duy Tân, Nguyễn Xuân Thọ}}
\newcommand{\Q}{\mathbb Q}
\newcommand{\Z}{\mathbb Z}
\newcommand{\F}{\mathbb F}
\newcommand{\C}{\mathbf C}
\newcommand{\Br}{\operatorname{Br}}
\newcommand{\Gal}{\operatorname{Gal}}
\newcommand{\ord}{\operatorname{ord}}
\newcommand{\trdeg}{\operatorname{trdeg}}
\newcommand{\eps}{\varepsilon}
\DeclareMathOperator{\Frac}{Frac}
\DeclareMathOperator{\Res}{Res}
\DeclareMathOperator{\bideg}{bideg}
\date{December 28, 2026}
\begin{document}
\title[Counterexamples to the Massey Vanishing Conjecture]{Counterexamples to the Massey Vanishing\\ Conjecture for odd primes}

\author{J\'an Min\'a\v{c}}
\address{Department of Mathematics, Western University, London, Ontario, Canada N6A 5B7}
\email{minac@uwo.ca}

\author{Nguy\~{\^e}n Duy T\^an}
\address{Faculty of Mathematics and Informatics, Hanoi University of Science and Technology, 1 Dai Co Viet Road, Hanoi, Vietnam}
\email{tan.nguyenduy@hust.edu.vn}

\author{Nguy\~{\^e}n Xu\^an Th\d{o}}
\address{Faculty of Mathematics and Informatics, Hanoi University of Science and Technology, 1 Dai Co Viet Road, Hanoi, Vietnam}
\email{tho.nguyenxuan1@hust.edu.vn}

\thanks{The first author is partially supported by the Natural Sciences and Engineering Research Council of Canada (NSERC) grant R0370A01. The second and third authors are supported by the Vietnam National Foundation for Science and Technology Development (NAFOSTED) under grant number 101.04-2023.21.}


\begin{abstract}
Let $p$ be an odd prime and let $\kappa$ be any field containing a primitive $p$th root of unity. We construct a finitely generated regular extension $F/\kappa$ of transcendence degree $2p$ and independent characters $a,b,c\in H^1(F,\F_p)$ such that $\langle a,b,c,a\rangle$ is defined and does not contain zero. This disproves the Massey Vanishing Conjecture of Min\'a\v{c} and T\^an and gives a negative answer to a question of Merkurjev and Scavia on formal Hilbert 90. We also give explicit examples of transcendence degree $2(p-1)$ over $\Q(\mu_p)$. For $p=3$ one of them is $\langle 91,2,3,91\rangle$ over the function field of a product of two Severi--Brauer surfaces over $\Q(\mu_3)$. The proof computes the bidegree of a resultant in two ways. Adjoining one indeterminate also gives examples with four linearly independent characters.
\end{abstract}
\maketitle

\section{Introduction}\label{intro}

\subsection{Results}
Let $G$ be a profinite group, $p$ a prime and $n\ge3$. The Massey product of $n$ characters $\chi_1,\ldots,\chi_n\in H^1(G,\F_p)$ is a subset
\[
 \langle\chi_1,\ldots,\chi_n\rangle\subset H^2(G,\F_p).
\]
It is said to be \emph{defined} if it is nonempty and to \emph{vanish} if it contains zero. For background on Massey products in Galois cohomology, see
\cite[Sections~2 and~3]{MT17}. We explain our sign convention in Section~\ref{conv}.
Hopkins and Wickelgren \cite{HoW} proved vanishing for defined triple products modulo $2$ over global fields of characteristic different from $2$. The first two authors extended this to all fields for $p=2$ \cite[Theorem~1.2]{MT17}. They conjectured that every defined product of length $n\ge3$ on the absolute Galois group of a field $F$ vanishes \cite[Conjecture~1.6]{MT17}, \cite[Conjecture~1.1]{MT16}. In the first of these papers $F$ is assumed to contain a primitive $p$th root of unity if $\operatorname{char}F\ne p$. For odd primes the conjecture fails for $n=4$, even with equal endpoints and in the presence of roots of unity.

\begin{theorem}\label{thm}
Let $p$ be an odd prime and let $\kappa$ be a field containing a primitive $p$th root of unity. There is a finitely generated regular extension $F/\kappa$ with $\trdeg_\kappa F=2p$ and there are linearly independent $a,b,c\in H^1(F,\F_p)$ such that
\[
 \langle a,b,c,a\rangle\ne\varnothing
 \qquad\text{and}\qquad
 0\notin\langle a,b,c,a\rangle .
\]
\end{theorem}

For instance, $\kappa$ may be $\Q(\mu_p)$, a finite field with a primitive $p$th root of unity, or $\C$.

We describe the common construction for our equal-endpoint examples. Let $L$ be a field containing a primitive $p$th root of unity $\zeta$. We use $\zeta$ to identify the twists and write $(u)$ for the Kummer character of $u\in L^\times$. For $t,B,C\in L^\times$ let
\[
 a=(t),\qquad b=(B),\qquad c=(C),\qquad a\ne0.
\]
Put $K=L(\theta)$, where $\theta^p=t$. For independent variables $x_0,\ldots,x_{p-1}$ and $y_0,\ldots,y_{p-1}$ over $K$ put
\[
 E=K\left(\frac{x_1}{x_0},\ldots,\frac{x_{p-1}}{x_0},
          \frac{y_1}{y_0},\ldots,\frac{y_{p-1}}{y_0}\right).
\]
Consider the substitution
\begin{equation}\label{action}
\begin{split}
 \sigma\theta&=\zeta\theta,\qquad \sigma|_L=1,\\
 (x_0,\ldots,x_{p-1})&\longmapsto(x_1,\ldots,x_{p-1},Bx_0),\\
 (y_0,\ldots,y_{p-1})&\longmapsto(y_1,\ldots,y_{p-1},Cy_0).
\end{split}
\end{equation}
Its $p$th iterate fixes $K$ and multiplies all the $x_i$ by $B$ and all the $y_i$ by $C$. Thus $\sigma$ has order $p$ on $E$. Let
\[
 F=E^{\langle\sigma\rangle}.
\]

\begin{theorem}\label{nonvan}
Let $p$ be odd and suppose that $a\cup b$ and $a\cup c$ are linearly independent in $H^2(L,\F_p)$. Then the restrictions of $a,b,c$ to $F$ are linearly independent and
\[
 0\notin\langle a,b,c,a\rangle\subset H^2(F,\F_p).
\]
\end{theorem}

The field $F$ is the function field of a product over $L$ of two Severi--Brauer varieties, each of dimension $p-1$. Their classes correspond, up to sign, to $a\cup b$ and $a\cup c$ (Remark~\ref{interpretation}). Thus $F$ is a generic splitting field of these two classes.

Theorem~\ref{nonvan} does not assert definedness. For Theorem~\ref{thm} we find a field $L$ of transcendence degree $2$ over $\kappa$ for which the product over $F$ is also defined. In a separate arithmetic construction we take $L=\Q(\mu_p)$.

\begin{theorem}\label{explicit}
Let $p$ be an odd prime and $L=\Q(\mu_p)$. Let $q_1,q_2$ be distinct prime numbers congruent to $1$ modulo $p$ such that
\begin{enumerate}
\item[(i)] $q_1q_2\equiv1\pmod{p^2}$;
\item[(ii)] for each $j$, neither $2$ nor $3$ is a $p$th power modulo $q_j$;
\item[(iii)] for $m,n\in\Z$, if $2^m3^n$ is a $p$th power modulo both primes, then $p$ divides both $m$ and $n$.
\end{enumerate}
Take $t=q_1q_2$, $B=2$ and $C=3$ in \eqref{action}. Then $a,b,c$ are linearly independent in $H^1(F,\F_p)$, and $\langle a,b,c,a\rangle$ is defined and does not contain zero. Moreover $\trdeg_LF=2(p-1)$, and there are infinitely many such pairs $q_1,q_2$.
\end{theorem}

For $p=3$ we may take $q_1=7$ and $q_2=13$. Thus $\langle 91,2,3,91\rangle$ is a counterexample over a field of transcendence degree $4$ over $\Q(\mu_3)$ (Example~\ref{ninetyone}).

Corollary~\ref{indfour} shows that one can keep the first three characters and change the last over $F(W)$ to obtain four independent entries. The resulting examples have transcendence degrees $2p+1$ over $\kappa$ and $2p-1$ over $\Q(\mu_p)$, respectively.

\subsection{Known cases}
Triple products vanish whenever they are defined, for all primes and all fields. For odd primes this was proved by the first two authors over global fields containing $\mu_p$ \cite{MT15}, and by Matzri \cite{Ma14}, Efrat and Matzri \cite{EM} and the first two authors \cite{MT16} over fields containing $\mu_p$. The last paper also removes the assumption on roots of unity. For odd $p$ with $\mu_p\subset F$, see also \cite[Theorem~C]{LLSWW}. Harpaz and Wittenberg proved the conjecture for number fields for all primes and all lengths \cite{HW}. For fourfold products modulo $2$ it was proved over number fields by Guillot, Min\'a\v{c} and Topaz with an appendix by Wittenberg \cite{GMT}, and over all fields by Merkurjev and Scavia \cite[Theorem~1.2]{MSfour}, who first settled the case of equal endpoints \cite{MSdeg}. Together with Theorem~\ref{thm}, these results give a dichotomy. Among primes $p$, precisely $p=2$ has fourfold vanishing over every field. For every other prime, four is the first possible length of failure, even over extensions of an algebraically closed field.

The distinction between definedness and vanishing is essential here. If a product of length at least three is defined, then the cup product of each pair of consecutive entries vanishes. For $p=2$ an example over $\Q$ with vanishing adjacent cups and an empty fourfold product was suggested by Harpaz and appears in Wittenberg's appendix \cite[Example~A.15]{GMT}. Merkurjev and Scavia constructed such examples for every prime \cite[Theorem~1.3]{MSnf}. In our examples the product is defined, and \emph{every} defining system gives a nonzero class.

Our construction is particularly close to that of Merkurjev and Scavia in \cite[\S6, proof of Theorem~6.3(a)]{MSdeg}. For the same word $\langle a,b,c,a\rangle$ modulo $2$, they start with $c=1-b$ in multiplicative notation and use conic function fields to split the two outer symbols, obtaining an undefined product. Their parity argument counts divisor multiplicities on a conic. In \cite{MSnf} they instead split the middle symbol by passing to the function field of its Severi--Brauer variety. Here we arrange a common middle cochain before splitting the outer symbols. The resulting product is defined, and we use exact norms and a count of multiplicities modulo $p^3$ to exclude zero.

\subsection{What distinguishes the prime two?}

In our construction we need $a\cup b$ and $a\cup c$ to be linearly independent over $L$. Write $m,n\in\F_p$ for the coefficients in a putative relation
\[
 m(a\cup b)+n(a\cup c)=a\cup(mb+nc)=0.
\]
In Proposition~\ref{general}, residues at two polynomial primes allow us to test $mb+nc$ on two elements of the Heisenberg group whose $(b,c)$-coordinates are $(1,1)$ and $(1,-1)$. The resulting values $m+n$ and $m-n$ cannot both vanish for a nonzero pair when $p$ is odd. At two the tests coincide. Moreover, in $U_3(\F_2)$ every lift of $(1,1)$ squares to the nonidentity central element. Thus the cyclic subgroup it generates meets both coordinate kernels nontrivially, whereas the norm construction in Section~\ref{construction} uses trivial intersections. The same order issue occurs in the Frobenius calculation in Section~\ref{small}. These observations explain the restriction of our construction to odd primes. Does every defined fivefold product modulo two vanish over every field?

More generally, for which triples $(n,p,F)$ does every defined product of $n$ characters of $G_F$ modulo $p$ contain zero? Even for odd $p$, appending a character to our example cannot settle the next length. A defining system for the longer word would already give a vanishing system on its initial four entries. The number field theorem also makes it natural to ask how few independent variables over a number field suffice for failure.

\subsection{Formal Hilbert 90 and Massey products}
Let $\vartheta\colon G\to\Z_p^\times$ be a continuous character. The pair $(G,\vartheta)$ satisfies \emph{formal Hilbert 90} if for every open subgroup $H$ of $G$ and every $m\ge1$ the reduction map
$H^1(H,\Z/p^m\Z(1))\to H^1(H,\F_p(1))$
is surjective, where the action is given by $\vartheta$. Merkurjev and Scavia asked whether the existence of such a $\vartheta$ implies Massey vanishing \cite[Question~1.2]{MS}. They proved this for triple products. For $p=2$ they also proved that formal Hilbert 90 implies vanishing of every defined product $\langle a,b,c,a\rangle$ \cite[Theorem~1.4]{MS}. Thus the contrast with odd primes already occurs for this particular word.

\begin{corollary}\label{cor:formal}
   For every odd prime $p$, formal Hilbert 90 does not imply Massey vanishing for $n=4$.
\end{corollary}
\begin{proof}
Take $G=G_F$ for the field of Theorem~\ref{thm} with $\kappa=\C$. Since $F$ contains all roots of unity, the cyclotomic character is trivial. For an open subgroup $G_{F'}$ of $G$, Kummer theory identifies the reduction map with the quotient map $F'^\times/F'^{\times p^m}\to F'^\times/F'^{\times p}$, which is surjective.
\end{proof}

\subsection{Idea of the proof}
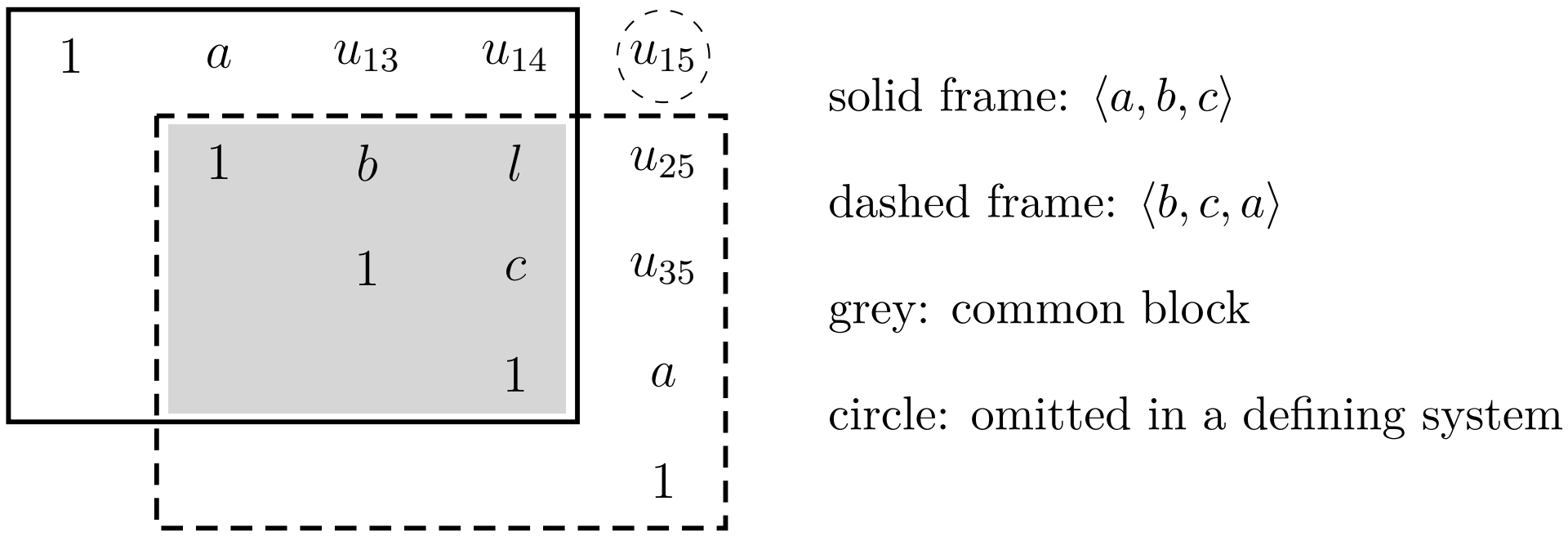
\begin{figure}[ht]
\centering
\begin{tikzpicture}[x=1.2cm,y=.86cm,every node/.style={font=\large}]
 \fill[black!16] (.66,-.64) rectangle (3.34,-3.36);
 \foreach \i in {0,...,4} \node at (\i,-\i) {$1$};
 \node at (1,0) {$a$}; \node at (2,-1) {$b$}; \node at (3,-2) {$c$}; \node at (4,-3) {$a$};
 \node at (2,0) {$u_{13}$}; \node at (3,-1) {$l$}; \node at (4,-2) {$u_{35}$};
 \node at (3,0) {$u_{14}$}; \node at (4,-1) {$u_{25}$};
 \node[draw,circle,dashed,inner sep=1.5pt] at (4,0) {$u_{15}$};
 \draw[line width=1.1pt] (-.42,.44) rectangle (3.42,-3.44);
 \draw[line width=1.1pt,dash pattern=on 5pt off 3pt] (.58,-.56) rectangle (4.42,-4.44);
 \node[anchor=west,font=\normalsize] at (5.0,-.4) {solid frame: $\langle a,b,c\rangle$};
 \node[anchor=west,font=\normalsize] at (5.0,-1.4) {dashed frame: $\langle b,c,a\rangle$};
 \node[anchor=west,font=\normalsize] at (5.0,-2.4) {grey: common block};
 \node[anchor=west,font=\normalsize] at (5.0,-3.4) {circle: omitted in a defining system};
\end{tikzpicture}
\caption{A defining system for $\langle a,b,c,a\rangle$.}\label{fig:matrix}
\end{figure}

To define $\langle a,b,c,a\rangle$ we must make the triples $\langle a,b,c\rangle$ and $\langle b,c,a\rangle$ vanish with the same cochain $l$ for the pair $b,c$ (Figure~\ref{fig:matrix}). To exclude zero we must allow even this common cochain to change.

\emph{Definedness.} Once adjacent cups vanish, for fixed $l$ with $dl=-b\cup c$ the existence of a defining system amounts to two norm conditions (Lemma~\ref{middle}). We satisfy both by means of two cyclic subgroups of the Heisenberg group $U_3(\F_p)$. Here we need that $p$ is odd: then $U_3(\F_p)$ has exponent $p$.

\emph{Exclusion of zero.} If zero belongs to the product, the entries $u_{13}$ and $u_{35}$ give functions $P,Q\in E^\times$ with
\[
 (P)\cup c=b\cup(Q)=(P)\cup(Q)=0,
\]
and with prescribed quotients $\sigma P/P$ and $\sigma Q/Q$ modulo $p$th powers. We also need the exact norms of the $p$th roots which occur here (Lemma~\ref{necessary}).

The main argument in Sections~\ref{obstruction} and~\ref{local} computes the bidegree of a single resultant in two ways. Reducing the exponents of the irreducible factors of $P,Q$ modulo $p$ gives forms $D_P,D_Q$ whose bidegrees modulo $p^2$ are determined by the exact norms (Lemma~\ref{bidegrees}). The first two cup relations control stabilizers (Lemma~\ref{stab}). Removing from $D_P$ all factors shared with $D_Q$ therefore gives coprime forms $D$ and $G=D_Q$ of bidegrees $(-p,0)$ and $(0,p)$ modulo $p^2$ (Lemma~\ref{global}).

Let $X,Y$ be independent copies of the list of all $2p$ variables. On the generic line $X+TY$, the resultant $\Res_T(D(X+TY),G(X+TY))$ has bidegree $(-p^2,-p^2)$ modulo $p^3$. We now use $(P)\cup(Q)=0$. Its residues yield the row congruences of Lemma~\ref{row}. The stabilizer bound gives a further factor of $p$ in the multiplicity of each resultant factor with nontrivial stabilizer in $V=\Gal(K(\sqrt[p]B,\sqrt[p]C)/K)$ (Lemma~\ref{orbit}). Counting orbits and applying the norm criterion over $L$ now give bidegree $(0,0)$ modulo $p^3$, a contradiction.

\section{Notation and three lemmas}\label{conv}
Except in Remark~\ref{two}, $p$ is odd. All cochains are continuous. Our fields contain a fixed primitive $p$th root of unity $\zeta$. We write $G_k$ for the absolute Galois group of a field $k$, $H^i(k)=H^i(G_k,\F_p)$, and $k_d$ for the fixed field of the kernel of a character $d$. We use the same letters for classes and their restrictions. Our convention for Kummer characters is $g(\sqrt[p]{u})/\sqrt[p]{u}=\zeta^{(u)(g)}$. In particular $H^2(k)$ is identified with $\Br(k)[p]$. Since $-1=(-1)^p$, $(-1)=0$ in $H^1(k)=k^\times/(k^\times)^p$. We recall the cyclic algebra identities \cite[Chapter~4]{GS}
\begin{align}
 \ker\bigl(H^2(k)\to H^2(k_d)\bigr)&=d\cup H^1(k),\label{cyclic}\\
 d\cup(u)=0 &\quad\Longleftrightarrow\quad u\in N_{k_d/k}(k_d^\times).\label{normtest}
\end{align}
For example $u$ is the norm of $\sqrt[p]u$ if $(u)\ne0$. Thus $(u)\cup(u)=0$ for all $u$.

Write $U_n=U_n(\F_p)$ for the upper unitriangular group and $\overline U_5$ for the quotient of $U_5$ by its central $(1,5)$ entry. We use $du(g,h)=u(g)+u(h)-u(gh)$. By Dwyer's theorem (\cite{Dw}, \cite[Theorem~2.4]{MSnf}), a defining system for $\langle a,b,c,a\rangle$ is a continuous homomorphism $G_F\to\overline U_5$ with first superdiagonal $(a,b,c,a)$, and the product vanishes if and only if there is a continuous homomorphism $G_F\to U_5$ with this superdiagonal. In terms of the entries this means
\begin{equation}\label{entries}
 du_{ij}=-\sum_{i<r<j}u_{ir}\cup u_{rj},
\end{equation}
with the equation for $(1,5)$ omitted for definedness. The value of a defining system is, up to sign, the class of the right hand side for $(1,5)$.

Our convention differs from that of \cite[Definition~2.1]{MT17}. If $a_{ij}$ are the cochains there, then $u_{ij}=(-1)^{j-i-1}a_{ij}$ satisfies \eqref{entries}. Indeed, the adjacent entries are unchanged and the two signs in each cup product multiply to $(-1)^{j-i-2}$.

\begin{lemma}\label{res}
Let $v$ be a normalized discrete valuation of a field $k$. Let $f,g\in k^\times$ and put $m=v(f)$ and $n=v(g)$. If $(f)\cup(g)=0$, then the image of $g^m/f^n$ in the residue field is a $p$th power.
\end{lemma}
\begin{proof}
Put $u=g^m/f^n$. If $p\mid m$ and $p\mid n$, then $u$ is the $p$th power of a unit. Otherwise, interchanging $f$ and $g$ if necessary, we may assume $p\nmid m$. We have $(f)\cup(u)=m(f)\cup(g)-n(f)\cup(f)=0$.

Let $\alpha^p=f$. Since $p\nmid m$, we have $[k(\alpha):k]=p$. By \eqref{normtest} write $u=N_{k(\alpha)/k}(w)$, where $w=\sum_{j=0}^{p-1}w_j\alpha^j$. Extend $v$ to $k(\alpha)$. The values $v(w_j)+jm/p$ for $w_j\ne0$ are distinct modulo $\Z$. Thus $w$ and all its conjugates have the same valuation, equal to the smallest of these values. Since $v(u)=0$, this minimum is zero and is attained at $j=0$. All conjugates therefore have residue $\bar w_0$, so $\bar u=\bar w_0^p$.
\end{proof}

For the next two lemmas we keep the notation and hypotheses of Theorem~\ref{nonvan}.

\begin{lemma}\label{indep}
The characters $a,b,c$ are linearly independent over $L$, and $b,c$ are linearly independent over $K$. For $m,n\in\Z$ we have
\begin{equation}\label{criterion}
 B^m C^n\in N_{K/L}(K^\times)
 \quad\Longleftrightarrow\quad m\equiv n\equiv0\pmod p.
\end{equation}
\end{lemma}
\begin{proof}
Let $\alpha a+\beta b+\gamma c=0$ in $H^1(L)$. Cupping with $a$ gives $\beta\,(a\cup b)+\gamma\,(a\cup c)=0$, so $\beta=\gamma=0$, and then $\alpha=0$ because $a\ne0$. The kernel of $H^1(L)\to H^1(K)$ is spanned by $a$, which gives the statement over $K$. By \eqref{normtest}, $B^mC^n$ is a norm if and only if $m\,(a\cup b)+n\,(a\cup c)=0$.
\end{proof}

We use \eqref{action} also on polynomials in the $x_i,y_i$ over $K$. We give each $x_i$ degree $(1,0)$ and each $y_i$ degree $(0,1)$. For a quotient $H$ of bihomogeneous forms we write $\bideg H$ for the difference of their bidegrees and $\deg H$ for the sum of its two components. Clearing powers of $x_0,y_0$ identifies $E^\times$ with the quotients of bidegree $(0,0)$. If $\bideg H=(d,e)$, then
\begin{equation}\label{iterate}
 \sigma^p H=B^dC^eH.
\end{equation}

\begin{lemma}\label{overF}
We have $E=F(\theta)=F_a$ and $a(\sigma)=1$. The characters $a,b,c$ are linearly independent over $F$, and $a\cup b=c\cup a=0$ in $H^2(F)$. The extension $F/L$ is finitely generated and regular of transcendence degree $2(p-1)$.
\end{lemma}
\begin{proof}
The first statement follows since $[E:F]=p$, $\theta^p=t$ and $\sigma\theta=\zeta\theta$. The extension $E/K$ is purely transcendental, so $b,c$ remain independent over $E$ by Lemma~\ref{indep}. Restricting a relation $\alpha a+\beta b+\gamma c=0$ from $F$ to $E$ gives $\beta=\gamma=0$, and then $\alpha=0$ since $a\ne0$ over $F$. The norm of $x_1/x_0$ from $E$ to $F$ is a telescoping product,
\[
 N_{E/F}\Bigl(\frac{x_1}{x_0}\Bigr)
 =\frac{x_1}{x_0}\cdot\frac{x_2}{x_1}\cdots\frac{x_{p-1}}{x_{p-2}}\cdot\frac{Bx_0}{x_{p-1}}=B,
\]
and similarly $N_{E/F}(y_1/y_0)=C$. Now apply \eqref{normtest}.

The coefficients of the $\sigma$-orbit polynomials of generators of $E/L$ generate over $L$ a field over which $E$, hence $F$, is finite. Thus $F/L$ is finitely generated of transcendence degree $2(p-1)$ and is separable as a subextension of the separably generated extension $E/L$. If $z\in F$ is algebraic over $L$, then $z\in K$, because $K$ is algebraically closed in $E$. So $z\in K^{\langle\sigma\rangle}=L$. Hence $F/L$ is regular.
\end{proof}

\section{Construction of a defined product}\label{construction}
\subsection{The common middle entry}
Let $F$ be a field and let $a,b,c\in H^1(F)$ satisfy $a\cup b=b\cup c=c\cup a=0$. Fix a cochain $l$ with $dl=-b\cup c$. For $i=b,c$ its restriction $l_i$ to $G_{F_i}$ is a character, since $b\cup c$ restricts to the zero cochain there.

\begin{lemma}\label{middle}
There is a defining system for $\langle a,b,c,a\rangle$ with $u_{24}=l$ if and only if
\begin{equation}\label{test}
 a\cup l_c=0\quad\text{in }H^2(F_c)\qquad\text{and}\qquad
 l_b\cup a=0\quad\text{in }H^2(F_b).
\end{equation}
\end{lemma}
\begin{proof}
Choose cochains $u_{13}$ and $u_{35}$ with $du_{13}=-a\cup b$ and $du_{35}=-c\cup a$. By \eqref{entries} we have to solve $du_{14}=-\Phi$ and $du_{25}=-\Psi$, where
\[
 \Phi=a\cup l+u_{13}\cup c,\qquad \Psi=b\cup u_{35}+l\cup a .
\]
These are cocycles, since $d\Phi=-a\cup dl+du_{13}\cup c=a\cup b\cup c-a\cup b\cup c=0$ and similarly $d\Psi=0$. On $G_{F_c}$ the cochain $c$ is zero, so $\Phi$ restricts to $a\cup l_c$. Similarly $\Psi$ restricts to $l_b\cup a$ on $G_{F_b}$. This gives the necessity of \eqref{test}. Conversely, by \eqref{cyclic} and graded commutativity, \eqref{test} gives $[\Phi]=f\cup c$ and $[\Psi]=b\cup g$ for some $f,g\in H^1(F)$. Replacing $u_{13},u_{35}$ by $u_{13}-f,u_{35}-g$ kills both classes without changing $du_{13}$, $du_{35}$ or $l$. We can now solve for $u_{14}$ and $u_{25}$.
\end{proof}

\begin{proposition}\label{passage}
Let $L$, $a,b,c$ and $F$ be as in Theorem~\ref{nonvan}. Suppose that there is a cochain $l$ on $G_L$ with
\begin{equation}\label{block}
 dl=-b\cup c,\qquad a\cup l_c=0\ \text{ in }H^2(L_c),\qquad l_b\cup a=0\ \text{ in }H^2(L_b).
\end{equation}
Then $\langle a,b,c,a\rangle$ is defined over $F$.
\end{proposition}
\begin{proof}
Over $F$ we have $a\cup b=c\cup a=0$ by Lemma~\ref{overF}, and $b\cup c=0$ already over $L$. Restricting \eqref{block} from $L_c,L_b$ to $F_c,F_b$ gives \eqref{test}, so Lemma~\ref{middle} applies.
\end{proof}

\subsection{Two norm polynomials}\label{normsec}
\begin{proposition}\label{general}
Let $k$ be a field containing $\mu_p$, and let $b,c\in H^1(k)$ be linearly independent with $b\cup c=0$. Let $L=k(w)$, where $w$ is an indeterminate. There are $t\in L^\times$ and a cochain $l$ such that $a=(t)$ satisfies \eqref{block}, and $a\cup b$, $a\cup c$ are linearly independent in $H^2(L)$.
\end{proposition}
\begin{proof}
Choose $l$ on $G_k$ with $dl=-b\cup c$. We use the same letter for its inflation to $G_L$. Then
\[
 g\longmapsto
 \begin{pmatrix}1&b(g)&l(g)\\0&1&c(g)\\0&0&1\end{pmatrix}
\]
is a homomorphism from $G_k$ to $U=U_3$. Independence gives lifts of $(1,0),(0,1)$ in the image. Their commutator generates the center, so the map is onto. Let $M/k$ be the corresponding extension with group $U$. For $i=b,c$ let $H_i=\ker(i\colon U\to\F_p)$. Then $k_i=M^{H_i}$, and $l_i$ is a character of $H_i$.

For $\eps=\pm1$ choose $s_\eps\in U$ with $b(s_\eps)=1$ and $c(s_\eps)=\eps$, and let $J_\eps=\langle s_\eps\rangle$. Since $p$ is odd, $(I+N)^p=I$ if $N^3=0$. Thus $J_\eps$ has order $p$. Since $i(s_\eps)\ne0$, we have $H_i\cap J_\eps=1$. By counting,
\begin{equation}\label{transversal}
 H_iJ_\eps=U\qquad(i=b,c,\ \eps=\pm1).
\end{equation}

Let $\eta_\eps$ be a generator of $k_\eps=M^{J_\eps}$ over $k$. Its stabilizer is $J_\eps$, so its conjugates are indexed by $U/J_\eps$. Let $f_\eps\in k[w]$ be its minimal polynomial, which has degree $p^2$. By \eqref{transversal} the group $H_i$ acts simply transitively on $U/J_\eps$. Therefore, for \emph{both} choices of $i$,
\[
 f_\eps(w)=\prod_{h\in H_i}(w-h\eta_\eps)=N_{M(w)/k_i(w)}(w-\eta_\eps).
\]
Put $t=f_{1}f_{-1}$ and $a=(t)$. We have $L_i=k_i(w)$, and $t$ is a norm from $M(w)$ to $L_i$. By transitivity it is a norm from the intermediate field cut out by $l_i$. Now \eqref{normtest} gives \eqref{block}.

We have $f_1\ne f_{-1}$. Otherwise $\eta_1$ and $\eta_{-1}$ would be conjugate, and so would be their stabilizers $J_1$ and $J_{-1}$. But the images of $J_1$ and $J_{-1}$ in the abelian group $U/[U,U]=\F_p^2$ are different lines. Thus $t$ has order one at $f_\eps$. Let $d=mb+nc\ne0$ with $m,n\in\F_p$. Since $p$ is odd, $m+\eps n\ne0$ for some $\eps$. Consider the valuation of $L$ at $f_\eps$. Its residue field is $k_\eps$. If $a\cup d=0$, then by Lemma~\ref{res} the restriction of $d$ to $k_\eps$ is zero. But this restriction is a character of $\Gal(M/k_\eps)=J_\eps$ with value $m+\eps n$ on $s_\eps$. Thus $a\cup d\ne0$.
\end{proof}

\begin{proof}[Proof of Theorem~\ref{thm}, assuming Theorem~\ref{nonvan}]
Let $k=\kappa(z)$ with $z$ transcendental and put $B=z$, $C=1-z$. The orders at $z=0$ and $z=1$ show that $b=(B)$ and $c=(C)$ are independent. Since $1-z$ is the norm of $1-\sqrt[p]z$, we have $b\cup c=0$. Take $L=\kappa(z,w)$ and $a$ from Proposition~\ref{general}. The product over $F$ is defined by Proposition~\ref{passage} and does not contain zero by Theorem~\ref{nonvan}. By Lemma~\ref{overF} the extension $F/L$ is finitely generated and regular, hence so is $F/\kappa$, and $\trdeg_\kappa F=2+2(p-1)=2p$.
\end{proof}

\subsection{Four independent characters}
\begin{corollary}\label{indfour}
Let $p$ be odd and let $F$ contain a primitive $p$th root of unity. Suppose that $a,b,c\in H^1(F)$ are independent and that $\langle a,b,c,a\rangle$ is defined and does not contain zero. For an indeterminate $W$ there exists $d\in H^1(F(W))$ such that $a,b,c,d$ are independent and $\langle a,b,c,d\rangle$ is defined and does not contain zero.
\end{corollary}
\begin{proof}
Fix a defining system and put $l=u_{24}$. The middle block with entries $b,l,c$ cuts out a Galois extension $M/F$ with group $G=U_3$. Indeed, the image surjects onto the first superdiagonal by independence, and the commutator of lifts of its standard basis generates the centre. Choose $M=F(\eta)$ and put
\[
 u=N_{M(W)/F(W)}(1-W\eta)=\prod_{s\in G}(1-Ws(\eta)),\qquad d=a+(u).
\]
The roots of $u$ are distinct and form one orbit, so $u$ is irreducible of degree $p^3$. Its valuation gives order one on $u$ and zero on constants. Since $H^1(F)\to H^1(F(W))$ is injective by Kummer theory and relative algebraic closedness, the four characters are independent.

By transitivity $u$ is a norm from $F_c(W)$. Moreover, writing $H=\Gal(M/F_b)$ and choosing representatives $s$ of the cosets $Hs$, we have
\[
 u=N_{M(W)/F_b(W)}\Bigl(\prod_{s\in H\backslash G}(1-Ws(\eta))\Bigr).
\]
Since $l_b$ factors through $H$, transitivity and \eqref{normtest} give $l_b\cup(u)=0$ over $F_b(W)$, and likewise $c\cup(u)=0$ over $F(W)$. Thus $c\cup d=0$ over $F(W)$ and $l_b\cup d=0$ over $F_b(W)$. The test in Lemma~\ref{middle} still applies with last entry $d$ (replace $a$ by $d$ in $du_{35}$, $\Psi$ and the second test only). The first test is unchanged, so the product is defined.

If it contained zero, restriction to $K=F((W))$ would give a homomorphism $G_K\to U_5$ with superdiagonal $(a,b,c,a)$, since $u(0)=1$ and Hensel's lemma makes $u$ a $p$th power in $K$. Let $N/K$ be the finite Galois $p$-extension cut out by this homomorphism. With compatible roots of $W$, put
\[
 T=\bigcup_{F',\,n\ge0} F'((W^{1/p^n})),
\]
where $F'$ runs through finite separable extensions in $F^{\rm sep}$. Every nonzero element of $T$ has a $p$th root in $T$. Indeed, separate a power of the uniformizer, a leading coefficient and a principal unit, and apply Hensel's lemma to the unit. Hence $N\subset T$, since otherwise the nontrivial finite $p$-group $\Gal(NT/T)$ would have a quotient of order $p$, contrary to Kummer theory. Acting on coefficients and fixing the chosen roots of $W$ gives a map $G_F\to\Gal(N/K)$ by normality. It is continuous since finitely many generators of $N/K$ lie in a single such series field. Composing with $\Gal(N/K)\hookrightarrow U_5$ preserves the constant characters, as is seen on their Kummer radicals. This contradicts nonvanishing over $F$.
\end{proof}

\section{Necessary conditions for vanishing}\label{obstruction}
We return to the setting of Theorem~\ref{nonvan}. We do not prescribe the middle cochain.

\begin{lemma}\label{necessary}
Let $\xi$ be the value of a defining system for $\langle a,b,c,a\rangle$ over $F$. There are $P,Q,r_1,r_2\in E^\times$ such that $\xi|_E=\pm(P)\cup(Q)$ and
\begin{align}
 &(P)\cup c=b\cup(Q)=0\qquad\text{in }H^2(E),\label{cups}\\
 &\sigma P/P=B^{-1}r_1^p,\qquad \sigma Q/Q=C\,r_2^p,\label{eigen}\\
 &N_{E/F}(r_1)=B,\qquad N_{E/F}(r_2)=C^{-1}.\label{exact}
\end{align}
\end{lemma}
\begin{proof}
Let $(u_{ij})\colon G_F\to\overline U_5$ be the defining system. Since $a|_{G_E}=0$, the restrictions of $u_{13}$ and $u_{35}$ to $G_E$ are characters. Let $P,Q\in E^\times$ represent them. Restricting the equations \eqref{entries} for $u_{14},u_{25}$ to $G_E$ gives \eqref{cups}, and the class $\xi$ restricts to $\pm(P)\cup(Q)$.

Since $a,b,c$ are independent over $F$ by Lemma~\ref{overF}, we can choose $s\in G_F$ with
\[
 a(s)=1,\qquad b(s)=c(s)=0 .
\]
Then $s$ induces $\sigma$ on $E$. For $h\in G_E$, multiplication in the two $3\times3$ blocks gives
\[
 \begin{aligned}
 u_{13}(s^{-1}hs)-u_{13}(h)&=a(h)b(s)-a(s)b(h)=-b(h),\\
 u_{35}(s^{-1}hs)-u_{35}(h)&=c(h)a(s)-c(s)a(h)=c(h).
 \end{aligned}
\]
Choose $p$th roots $\alpha,\delta,\beta,\gamma$ of $P,Q,B,C$, respectively, and put
\[
 r_1=\beta\,\frac{s\alpha}{\alpha},\qquad
 r_2=\gamma^{-1}\frac{s\delta}{\delta}.
\]
The Kummer character of $\sigma P$ at $h$ is $u_{13}(s^{-1}hs)$, and similarly for $Q$. Hence
\[
 \frac{h(r_1)}{r_1}=\zeta^{b(h)-b(h)}=1,\qquad
 \frac{h(r_2)}{r_2}=\zeta^{-c(h)+c(h)}=1.
\]
Thus $r_1,r_2\in E^\times$, and raising to the $p$th power gives \eqref{eigen}.

Now $s$ fixes $\beta,\gamma$ by our choice of $s$. Multiplication of the conjugates gives
\[
 N_{E/F}(r_1)=B\,\frac{s^p\alpha}{\alpha}=B\,\zeta^{u_{13}(s^p)},\qquad
 N_{E/F}(r_2)=C^{-1}\frac{s^p\delta}{\delta}=C^{-1}\zeta^{u_{35}(s^p)}.
\]
Both outer $3\times3$ blocks of the image of $s$ have the form $I+N$ with $N^2=0$, since $a(s)b(s)=c(s)a(s)=0$. Hence both blocks of $s^p$ are the identity. This proves \eqref{exact}.
\end{proof}

By independence of the adjacent characters in each block, the two outer $3\times3$ blocks define Heisenberg extensions.
For the corresponding explicit construction by means of norms, see Min\'a\v{c}--T\^an \cite[Section~2.2]{MT17b}.
The exponents of $B$ and $C$ in \eqref{eigen} have opposite signs because $a$ occurs first in $(a,b)$ and last in $(c,a)$.

\begin{proposition}\label{impossible}
There are no $P,Q,r_1,r_2\in E^\times$ satisfying \eqref{cups}--\eqref{exact} and $(P)\cup(Q)=0$.
\end{proposition}

By Lemmas~\ref{overF} and \ref{necessary}, Proposition~\ref{impossible} implies Theorem~\ref{nonvan}. We prove the proposition in the rest of this section and in Section~\ref{local}. Suppose that $P,Q,r_1,r_2$ satisfy \eqref{cups}--\eqref{exact}. The relation $(P)\cup(Q)=0$ will enter only in Lemma~\ref{row}.

\subsection{Reduction of exponents}
Put
\[
 K'=K(\sqrt[p]B,\sqrt[p]C),\qquad S=K'[x_0,\ldots,x_{p-1},y_0,\ldots,y_{p-1}].
\]
We use two commuting actions on $S$. The group
$V=\Gal(K'/K)$ acts on coefficients alone. By Lemma~\ref{indep} it is identified with $\F_p^2$ by $(b,c)$. We extend $\sigma$ to $S$ by fixing the chosen roots of $B,C$. This is possible, since $\Gal(K'/L)$ is identified with $\F_p^3$ by $(a,b,c)$.

We take irreducible elements of $S$ up to scalars. Factors of a bihomogeneous form are bihomogeneous by additivity of the least and greatest degrees in each variable block. For each irreducible form $f$ put
\[
 M_f=\ord_f P,\qquad N_f=\ord_f Q,
\]
and let $m_f,n_f\in\{0,\ldots,p-1\}$ be their residues modulo $p$. Put $D_P=\prod_f f^{m_f}$ and $D_Q=\prod_f f^{n_f}$. We normalize each $f$ to have leading coefficient one for a fixed monomial order. Then $V$ permutes the factors and preserves the orders, since $P$ and $Q$ have coefficients in $K$. Normalization is preserved by $V$ because it fixes the monomials. Hence
\begin{equation}\label{reduction}
 P=\lambda D_P h_1^p,\qquad Q=\mu D_Q h_2^p
\end{equation}
where $h_1=\prod_f f^{(M_f-m_f)/p}$ and similarly for $h_2$. Thus $D_P,D_Q,h_1,h_2$ are defined over $K$ and $\lambda,\mu\in K^\times$.

\begin{lemma}\label{bidegrees}
The forms $D_P,D_Q$ are preserved by $\sigma$ up to scalars. Moreover,
\[
 \bideg D_P\equiv(-p,0),\qquad \bideg D_Q\equiv(0,p)\pmod{p^2}.
\]
\end{lemma}
\begin{proof}
By \eqref{eigen} the exponents of each irreducible in $\sigma D_P$ and $D_P$ agree modulo $p$. They are therefore equal. The same holds for $D_Q$. Substituting \eqref{reduction} in \eqref{eigen} gives
\[
 \left(\frac{\sigma h_1}{h_1r_1}\right)^p
 =B^{-1}\frac{\lambda}{\sigma\lambda}\frac{D_P}{\sigma D_P}\in K^\times .
\]
Hence $\sigma h_1=\nu r_1h_1$ for some $\nu\in K^\times$, since $K$ is algebraically closed in the rational function field $K(x_0,\ldots,y_{p-1})$. Put $(d,e)=\bideg h_1$. Iterating and using \eqref{iterate} and \eqref{exact}, we get
\[
 B^dC^e=\frac{\sigma^p h_1}{h_1}
 =N_{K/L}(\nu)N_{E/F}(r_1)=N_{K/L}(\nu)B.
\]
Thus $B^{d-1}C^e$ is a norm from $K/L$, giving $(d,e)\equiv(1,0)\pmod p$ by \eqref{criterion}. Since $\bideg P=(0,0)$, we get $\bideg D_P=-p(d,e)\equiv(-p,0)$. In the same way $\bideg h_2\equiv(0,-1)\pmod p$, and $\bideg D_Q\equiv(0,p)$.
\end{proof}

\begin{example}\label{running}
The signs can be checked on
$P_*=x_0^p/\prod_ix_i$ and $Q_*=\prod_iy_i/y_0^p$. Here \eqref{eigen} and \eqref{exact} hold with $r_1=x_1/x_0$ and $r_2=y_0/y_1$. We get $D_P=\prod_ix_i^{p-1}$ and $D_Q=\prod_iy_i$ of bidegrees $(p(p-1),0)$ and $(0,p)$. But $\ord_{x_1}P_*=-1$ and $C$ remains a non-$p$th power in the rational residue field over $K$. Thus $(P_*)\cup c\ne0$ by Lemma~\ref{res}.
\end{example}

\subsection{Removing the common factors}
\begin{lemma}\label{stab}
Let $V_f$ be the stabilizer of $f$ in $V$. If $m_f\ne0$, then $V_f\subseteq\ker c$. If $n_f\ne0$, then $V_f\subseteq\ker b$.
\end{lemma}
\begin{proof}
Let $v\in V_f$ and $c(v)\ne0$. Acting on coefficients, $v$ fixes $E$ and restricts to a generator of the Galois group of $E(\sqrt[p]C)$ over $E$. As $(P)\cup c=0$, we may write
\[
 P=N_{E(\sqrt[p]C)/E}(z)=\prod_{j=0}^{p-1}v^j(z).
\]
Since $v$ fixes $f$, we have $\ord_f v^j(z)=\ord_f z$ for all $j$. Thus $M_f=p\ord_f z$, so $m_f=0$. The second statement follows in the same way from $b\cup(Q)=0$.
\end{proof}

Consider the disjoint sets of irreducible forms
\[
 \mathcal I=\{f:m_f\ne0,\ n_f=0\},\qquad
 \mathcal J=\{f:n_f\ne0\},
\]
and put
\[
 D=\prod_{f\in\mathcal I} f^{m_f},\qquad G=\prod_{g\in\mathcal J}g^{n_g}=D_Q.
\]

\begin{lemma}\label{global}
The forms $D,G$ are relatively prime, are preserved up to scalars by $\sigma$ and $V$, and satisfy
\begin{equation}\label{target}
 \bideg D\equiv(-p,0),\qquad \bideg G\equiv(0,p)\pmod{p^2}.
\end{equation}
\end{lemma}
\begin{proof}
Both actions preserve the pairs $(m_f,n_f)$, hence the sets $\mathcal I,\mathcal J$ and the exponents. If $m_f$ and $n_f$ are both nonzero, Lemma~\ref{stab} gives $V_f\subseteq\ker b\cap\ker c=\{1\}$. Thus the factors removed from $D_P$ come in orbits of size $p^2$ with constant exponent and bidegree. Now apply Lemma~\ref{bidegrees}. In the row sums below we retain the original $m_f$ even for factors deleted from $D_P$.
\end{proof}

\section{Resultants on a generic line}\label{local}
Let $X,Y$ be two independent copies of the set of variables $(x_0,\ldots,x_{p-1},y_0,\ldots,y_{p-1})$. Put
\[
 A=K'[X,Y],\qquad \Omega=\Frac A,\qquad f_T=f(X+TY)
\]
for $f\in S$, where $T$ is an indeterminate. For the bidegree in $A$ we group together the $x$-variables of both copies and likewise the $y$-variables. We let $\sigma$ act on both copies, and $V$ on coefficients. Both fix $T$.

If $f$ is a form of total degree $d$, then $f_T$ has degree $d$ in $T$ and leading coefficient $f(Y)$. The substitution $X\mapsto X+TY$ is an automorphism of $A[T]$ fixing $Y$ and $T$. Hence, if $f$ is irreducible, then $f_T$ is a prime element of $A[T]$ of positive degree in $T$, and so it is irreducible in $\Omega[T]$. These prime ideals are disjoint from $A\setminus\{0\}$, so distinct ones remain distinct by contraction. For relatively prime bihomogeneous forms $f,g$ of positive total degrees $d,e$ put
\[
 [f,g]=\Res_T(f_T,g_T)\in A .
\]
This is nonzero. All coefficients of $f_T$ have bidegree $\bideg f$, and the Sylvester determinant has $e$ rows of coefficients of $f_T$ and $d$ rows of coefficients of $g_T$. Hence
\begin{equation}\label{resdeg}
 \bideg[f,g]=e\bideg f+d\bideg g,\qquad [g,f]=(-1)^{de}[f,g].
\end{equation}
Moreover $\sigma[f,g]=[\sigma f,\sigma g]$ and $v[f,g]=[vf,vg]$ for $v\in V$.

Put $\mathcal R=[D,G]$. By \eqref{target}, $\deg D\equiv-p$ and $\deg G\equiv p\pmod{p^2}$. In particular both are nonzero, hence positive. Each factor in the degree products is divisible by $p$, so the congruences modulo $p^2$ suffice. By \eqref{resdeg}
\begin{equation}\label{twice}
 \bideg\mathcal R
 =\deg G\,\bideg D+\deg D\,\bideg G
 \equiv p(-p,0)-p(0,p)=(-p^2,-p^2)\pmod{p^3}.
\end{equation}

Since $\mathcal R$ is bihomogeneous, so are its irreducible factors in $A$. We normalize them to have leading coefficient one. Fix such a factor $\pi$. For $f\ne g$ in $\mathcal I\cup\mathcal J$ put
\[
 e_\pi=\ord_\pi\mathcal R,\qquad
 i_\pi(f,g)=\ord_\pi[f,g]=i_\pi(g,f),
\]
and for $f\in\mathcal I\cup\mathcal J$ put
\[
 \rho_\pi(f)=\sum_{\substack{g\in\mathcal I\cup\mathcal J\\g\ne f}}
 (m_fn_g-n_fm_g)i_\pi(f,g).
\]

\begin{lemma}\label{row}
If $(P)\cup(Q)=0$, then $p\mid \rho_\pi(f)$ for every $f\in\mathcal I\cup\mathcal J$.
\end{lemma}
\begin{proof}
The substitution $f\mapsto f_T$ embeds $E$ in $\Omega(T)$. Thus $(P_T)\cup(Q_T)=0$. Apply Lemma~\ref{res} at $f_T$. The orders of $P_T,Q_T$ there are $M_f,N_f$. Let $\tau$ be the image of $T$ in $\Omega_f=\Omega[T]/(f_T)$. The factors $f_T$ cancel in $Q_T^{M_f}/P_T^{N_f}$, and we get
\begin{equation}\label{power}
 \gamma\prod_{g\ne f}g(X+\tau Y)^{k_g}\in \Omega_f^{\times p},
 \qquad k_g=M_fN_g-N_fM_g,
\end{equation}
where $\gamma\in K'^\times$ and the product runs over the other irreducibles occurring in $P$ or $Q$. By the product formula for the resultant
\[
 N_{\Omega_f/\Omega}\bigl(g(X+\tau Y)\bigr)=\prod_{f_T(\tau')=0}g(X+\tau'Y)
 =\frac{[f,g]}{f(Y)^{\deg g}},
\]
with multiplicities, also in the inseparable case, by triangularizing multiplication by $\tau$ over an algebraic closure. Take the norm of \eqref{power}. The leading coefficient $f(Y)$ cancels before reduction modulo $p$, since $k_f=0$ and
\[
 \sum_{g} k_g\deg g
 =M_f\sum_g N_g\deg g-N_f\sum_g M_g\deg g=M_f\deg Q-N_f\deg P=0.
\]
Consequently $\gamma^{\deg f}\prod_{g\ne f}[f,g]^{k_g}\in \Omega^{\times p}$. Taking $\ord_\pi$ and reducing the exponents modulo $p$ gives $\rho_\pi(f)\equiv0\pmod p$, since $m_g=n_g=0$ outside $\mathcal I\cup\mathcal J$.
\end{proof}

\begin{lemma}\label{orbit}
Suppose that $p\mid\rho_\pi(f)$ for every $f\in\mathcal I\cup\mathcal J$. Then $p\mid e_\pi$. If the stabilizer of $\pi$ in $V$ is nontrivial, then $p^2\mid e_\pi$.
\end{lemma}
\begin{proof}
By multiplicativity of the resultant, $\mathcal R=\prod_{f\in\mathcal I,\,g\in\mathcal J}[f,g]^{m_fn_g}$. Hence
\begin{equation}\label{cut}
 e_\pi=\sum_{f\in\mathcal I,\,g\in\mathcal J}m_fn_g i_\pi(f,g)
 =\sum_{f\in\mathcal I}\rho_\pi(f)
 =-\sum_{g\in\mathcal J}\rho_\pi(g).
\end{equation}
Indeed, the terms with both indices in the same set cancel by symmetry of $i_\pi$ and antisymmetry of $m_fn_g-n_fm_g$. For $f\in\mathcal I$ and $g\in\mathcal J$ we have $n_f=0$. This gives $p\mid e_\pi$.

Let $v\ne1$ stabilize $\pi$. If $c(v)\ne0$, then $v$ fixes no form in $\mathcal I$ by Lemma~\ref{stab}. If $b(v)\ne0$, then $v$ fixes no form in $\mathcal J$. At least one of these alternatives holds. In the corresponding sum in \eqref{cut} every orbit under $\langle v\rangle$ has size $p$. The summands are divisible by $p$, and they are constant on each orbit, since $v[f,g]=[vf,vg]$ and $v$ fixes $\pi$. Thus $p^2\mid e_\pi$.
\end{proof}

\begin{proof}[Proof of Proposition~\ref{impossible}]
Separate the factors of $\mathcal R$ according as $p^2$ divides their exponent or not. By Lemmas~\ref{row} and \ref{orbit}, up to a scalar,
\[
 \mathcal R=W_1^p W_2^{p^2},\qquad
 W_1=\prod_{p^2\nmid e_\pi}\pi^{e_\pi/p},\qquad
 W_2=\prod_{p^2\mid e_\pi}\pi^{e_\pi/p^2}.
\]
The group $V$ permutes the factors $\pi$ and preserves their exponents and bidegrees. Every factor of $W_1$ has trivial stabilizer in $V$ by Lemma~\ref{orbit}. Thus its orbit has size $p^2$, and
\[
 \bideg W_1\equiv(0,0)\pmod{p^2}.
\]
For $\tau=\sigma$ or $\tau\in V$, write $\tau D=uD$ and $\tau G=vG$. Then $\tau\mathcal R=u^{\deg G}v^{\deg D}\mathcal R$, so both sets of factors are stable with multiplicities. As $V$ permutes the normalized factors with their exponents, $W_2\in K[X,Y]$. Since $\sigma$ also preserves the exponents, $\sigma W_2=\nu W_2$ for some $\nu\in K^\times$. If $\bideg W_2=(i,j)$, applying \eqref{iterate} to the two copies of the variables gives
\[
 B^iC^j W_2=\sigma^p W_2=N_{K/L}(\nu)W_2 .
\]
By \eqref{criterion} we have $p\mid i$ and $p\mid j$. It follows that
\[
 \bideg\mathcal R=p\bideg W_1+p^2\bideg W_2\equiv(0,0)\pmod{p^3},
\]
contrary to \eqref{twice}.
\end{proof}

If zero belonged to the product, Lemma~\ref{necessary} applied to a defining system of value zero would give precisely the data ruled out by Proposition~\ref{impossible}. Together with Lemma~\ref{overF} this proves Theorem~\ref{nonvan}. Applying this result to the construction of Proposition~\ref{general}, for which Proposition~\ref{passage} supplies definedness as shown in Section~\ref{construction}, completes the proof of Theorem~\ref{thm}.

\section{Arithmetic examples}\label{small}
Let $L=\Q(\mu_p)$, $b=(2)$, $c=(3)$ and $\beta=\sqrt[p]2$. Since $2$ has valuation one above $2$, $[L(\beta):L]=p$. For odd $p$, evaluating $X^p+2=\prod_{i=0}^{p-1}(X+\zeta^i\beta)$ at $X=1$ gives
\begin{equation}\label{three}
 N_{L(\beta)/L}(1+\beta)=\prod_{i=0}^{p-1}(1+\zeta^i\beta)=1+2=3 .
\end{equation}

\begin{lemma}\label{heis}
There is a cochain $l$ on $G_L$ with $dl=-b\cup c$ such that the homomorphism
$G_L\to U_3(\F_p)$ with entries $b,l,c$ is unramified at every prime of $L$ not dividing $6p$.
\end{lemma}
\begin{proof}
For each $i\in\F_p$ independently choose $\delta_i$ with $\delta_i^p=1+\zeta^i\beta$. For $g\in G_L$ define $z_i(g)\in\F_p$ by
\[
 g(\delta_{i-b(g)})=\zeta^{z_i(g)}\delta_i .
\]
Then $z_i(gh)=z_i(g)+z_{i-b(g)}(h)$. By \eqref{three} the product of all $\delta_i$ is a $p$th root of $3$, so $\sum_iz_i=c$. Put $l=\sum_i i\,z_i$. Shifting the index of summation we get
\[
 l(gh)=l(g)+l(h)+b(g)c(h),
\]
so $dl=-b\cup c$. All these functions factor through $\Gal(M'/L)$, where $M'=L(\beta,\delta_0,\ldots,\delta_{p-1})$. By \eqref{three} the elements $1+\zeta^i\beta$ are units outside the primes above $3$. Hence $M'/L$ is unramified outside $6p$, since adjoining a $p$th root of a unit at a finite place of residue characteristic different from $p$ is unramified.
\end{proof}

\begin{proof}[Proof of Theorem~\ref{explicit}]
Put $t=q_1q_2$ and take $l$ from Lemma~\ref{heis}. We verify \eqref{block} and the independence of $a\cup b$ and $a\cup c$. Then Proposition~\ref{passage} and Theorem~\ref{nonvan} apply. Note that $q_1,q_2$ do not divide $6p$, since they are greater than $p$.

\emph{The primes dividing $6p$.} The character $a$ is trivial there, because $t$ is a $p$th power in $\Q_2$, $\Q_3$ and $\Q_p$. Indeed, $\Z_2^\times$ is a pro-$2$ group. If $p\ne3$, then $\Z_3^\times\simeq\Z/2\times\Z_3$. In both groups all elements are $p$th powers. Finally $1+p^2\Z_p=(1+p\Z_p)^p$ contains $t$ by (i).

\emph{The two cup products.} Let $i$ be one of $b,c$ and let $v'$ be a place of $L_i$ above a place $v$ of $L$. We show that $a\cup l_i$ vanishes at $v'$. If $v$ is archimedean, it is complex. If $v$ divides $6p$, then $a$ is trivial at $v$. If $v$ does not divide $6pt$, then $a$ and $l_i$ are unramified at $v'$, so their cup product is zero. Let $v$ divide $q_j$. Then $L_v=\Q_{q_j}$. The homomorphism of Lemma~\ref{heis} is unramified at $v$. Let $g\in U_3(\F_p)$ be the image of a Frobenius element. By (ii) we have $i(g)\ne0$. Thus $v$ is inert in $L_i$, and a Frobenius element at $v'$ has image $g^p$. Since $p$ is odd, $g^p=1$, and $l_i$ is trivial at $v'$. By the theorem of Albert, Brauer, Hasse and Noether \cite[Chapter~VIII]{NSW} we have $a\cup l_i=0$ in $H^2(L_i)$.

\emph{Independence.} Let $(m,n)\in\F_p^2$ be nonzero. By (iii) there is $j$ such that $2^m3^n$ is not a $p$th power modulo $q_j$. The element $t$ has valuation one at a prime of $L$ above $q_j$, and the residue field is $\F_{q_j}$. By Lemma~\ref{res} we have $a\cup(mb+nc)\ne0$.

\emph{Existence.} If $2^m3^n$ is a $p$th power in $\Q(\mu_{p^2})$, then the real field $\Q(\sqrt[p]{2^m3^n})$ is contained in an abelian extension of $\Q$ and is therefore normal over $\Q$. All its conjugate radicals would be real, yet $X^p-2^m3^n$ has just one real root. Thus the radical is rational, so $p$ divides $m$ and $n$. Hence the extension $\Q(\mu_{p^2},\sqrt[p]2,\sqrt[p]3)$ of $\Q(\mu_{p^2})$ has group $\F_p^2$, by $(b,c)$. Over $\Q$, conjugation acts on this subgroup by cyclotomic scalars. Chebotarev over $\Q$ gives infinitely many primes $q_1$ and $q_2$, congruent to $1$ modulo $p^2$, with Frobenius elements in the conjugacy classes of $(1,1)$ and $(1,-1)$, respectively. Each class consists of nonzero multiples of its indicated vector. Thus (i) and (ii) hold, and (iii) holds since $m+n$ and $m-n$ do not both vanish modulo $p$ unless $m$ and $n$ do.
\end{proof}

\begin{example}\label{ninetyone}
Let $p=3$, $\omega=\zeta$, $q_1=7$ and $q_2=13$. The nonzero cubes modulo $7$ are $\pm1$ and those modulo $13$ are $\pm1,\pm5$. Hence $2$ and $3$ are not cubes modulo $7$ or $13$. Furthermore $2\cdot3\equiv-1$ is a cube modulo $7$ and $2\cdot3^{-1}\equiv5$ is a cube modulo $13$. Therefore $2^m3^n$ is a cube modulo $7$ only if $m\equiv n$, and modulo $13$ only if $m\equiv-n\pmod3$. Finally $91\equiv1\pmod9$. Thus (i)--(iii) hold. Explicitly, let $u_1,u_2,v_1,v_2$ be independent variables, let $E=\Q(\omega,\sqrt[3]{91})(u_1,u_2,v_1,v_2)$, and let $\sigma$ be the automorphism of order $3$ fixing $\omega$ with
\[
 \sqrt[3]{91}\mapsto\omega\sqrt[3]{91},\qquad
 u_1\mapsto\frac{u_2}{u_1},\quad u_2\mapsto\frac2{u_1},\qquad
 v_1\mapsto\frac{v_2}{v_1},\quad v_2\mapsto\frac3{v_1}.
\]
Here $u_i=x_i/x_0$ and $v_i=y_i/y_0$. Over $F=E^{\langle\sigma\rangle}$ the product $\langle91,2,3,91\rangle$ modulo $3$ is defined and does not contain zero. For $p=5,7,11,13$ one can take $q_1q_2=11\cdot191$, $29\cdot71$, $23\cdot463$, $79\cdot599$.
\end{example}

\section{Remarks}\label{complements}

\begin{remark}[The prime $2$]\label{two}
For $p=2$ retain the independence of $a\cup b,a\cup c$ in Theorem~\ref{nonvan} and assume also that $a,b,c$ are independent over $L$. The obstruction proof still applies using the tame symbol $(-1)^{mn}g^m/f^n$ in Lemma~\ref{res}. This sign is absorbed by $\gamma$ in \eqref{power}. Indeed, if both orders are even the sign is trivial. Otherwise arrange that $m$ is odd. Since $-f$ is a norm, $(f)\cup(f)=(f)\cup(-1)$, and the coefficient of $(f)\cup(-1)$ in the signed calculation is $mn-n$, which is even. Since defined fourfold products modulo $2$ vanish \cite[Theorem~1.2]{MSfour}, the product $\langle a,b,c,a\rangle$ over $F$ is then empty. Compare \cite[Theorem~6.3(a)]{MSdeg}. The constructions of Sections~\ref{normsec} and \ref{small} fail for $p=2$, because an element of $U_3(\F_2)$ with $b(s)=c(s)=1$ has order four. There is also a direct obstruction over $L$. Given $l$ on $G_L$ with $dl=-b\cup c$ and $b,c\ne0$, the transfers of $l_b,l_c$ to $L$ are respectively $c,b$. Indeed, for $g\notin\ker b$ the first transfer takes the value $l(g^2)=c(g)$, and this coset generates $G_L$. The second calculation is symmetric. Thus \eqref{block} would force $a\cup c=a\cup b=0$ by the projection formula.
\end{remark}

\begin{remark}[Severi--Brauer varieties]\label{interpretation}
Let $\varrho=\sigma|_K$, and let $\mathsf A$ be the matrix of the linear map $(x_0,\ldots,x_{p-1})\mapsto(x_1,\ldots,x_{p-1},Bx_0)$. Then $\mathsf A$ has coefficients in $L$ and $\mathsf A^p=B\cdot I$. The semilinear action $[x]\mapsto[\mathsf A^{-1}\varrho(x)]$ induces $f(x)\mapsto(\varrho f)(\mathsf Ax)$ on functions, giving the descent of $\mathbb P^{p-1}_K$ for the cyclic extension $K/L$. The corresponding variety $X_B$ over $L$ is a Severi--Brauer variety, and its class is given by the element $B^{\pm1}$ of $L^\times/N_{K/L}(K^\times)=\Br(K/L)$, that is, by $\pm(a\cup b)$. The same holds for $C$. By \eqref{action}, $E$ is the function field of $X_B\times X_C$ over $K$, and $F$ is its function field over $L$.
\end{remark}

\begin{remark}[Finitely generated subgroups]\label{fg}
For odd $p$, assume the elementary type result announced in \cite{Ps}. By \cite[Theorem~1.2]{Qu}, over fields with a primitive $p$th root of unity and finitely many $p$th power classes, vanishing of adjacent cups suffices for vanishing in every length $n\ge3$. In particular our product vanishes on each finitely generated closed subgroup $H$ of $G_F(p)$, although it does not vanish on $G_F(p)$. Indeed, if $F'$ is the fixed field of $H$ in $F(p)$, then $F'(p)=F(p)$ since $F(p)/F'$ is pro-$p$ and $F(p)$ contains $\mu_p$ and is closed under $p$th roots. Thus $H=G_{F'}(p)$. Defining systems and full lifts factor through the maximal pro-$p$ quotient since the target groups are finite $p$-groups. None of our proofs uses the elementary type assertion.
\end{remark}

\subsection*{Short history of this work and declaration on the use of AI}
The first two authors began studying the fourfold Massey vanishing conjecture without the use of AI tools. They were inspired by Merkurjev and Scavia's proof of fourfold Massey vanishing modulo~$2$ over arbitrary fields \cite{MSfour} and by their constructions of fields over which the strong Massey vanishing property fails \cite{MSnf}.

In the autumn of 2026, the third author joined the project, and we began using AI tools in our research. We investigated several fourfold products with repeated entries. We eventually concentrated on the question of whether every defined product of the form $\langle a,b,c,a\rangle$ must contain zero. Our sustained efforts to settle this question, with the assistance of OpenAI's ChatGPT and Codex and Anthropic's Claude, led to the counterexamples presented here.

We used ChatGPT and Codex in developing the construction and its proof, particularly the two norm polynomials and the ramification argument in an earlier draft, and in checking arguments and references. We used Claude in critically examining the proof and in discovering, proving and computationally checking the arithmetic examples. Claude also assisted with the TikZ diagrams and suggested the independent-entry construction in Corollary~\ref{indfour}. We used Codex to develop the Laurent series argument there. We used these tools in drafting and revising the manuscript.

Our supplementary symbolic calculations and Lean checks concerned selected identities only. The proofs in the paper are independent of these computations. We take responsibility for the mathematical arguments, the references and the presentation.

\subsection*{Acknowledgements}
We are grateful to Frauke Bleher, Simone Blumer, Ted Chinburg, Ido Efrat, Julian Feuerpfeil, Stefan Gille, Pierre Guillot, Oussama Hamza, Yonatan Harpaz, Yeuk Hay Joshua Lam, Yuan Liu, Christian Maire, Alexander Merkurjev, Quoc Thang Nguyen, Ambrus P\'al, Peikai Qi, Claudio Quadrelli, Gereon Quick, Ravi Ramakrishna, Federico Scavia, Andrew Schultz, Romyar Sharifi, Endre Szab\'o, Adam Topaz, Preston Wake, Jiuya Wang, Thomas Weigel, and Olivier Wittenberg for their inspiring work on Massey products and related questions.
The first two authors are particularly grateful for the fruitful discussions and collaborations on Massey products that they have enjoyed over the years with several of these colleagues. We apologize to any colleagues whose contributions we have inadvertently overlooked.

\subsection*{Related work}
\begingroup\emergencystretch=5em\relax After completing an earlier version of this manuscript, we became aware of a preprint by \mbox{requirebuzz}, \emph{Defined Fourfold Massey Products at Odd Primes: Nonvanishing and Splitting Index}, Hexagon:2612.10272v1, which also announces counterexamples to the fourfold Massey vanishing conjecture for every odd prime. We obtained our equal-endpoint examples independently by comparing two computations of the bidegree of a resultant. For four independent entries, compare Corollary~I.10.2 of that preprint with Corollary~\ref{indfour} here, which preserves the first three characters over a rational extension in one variable.\par\endgroup

\end{document}